\documentclass[12pt,a4paper]{article}
\pdfoutput=1

\usepackage[T1]{fontenc}
\usepackage[utf8]{inputenc}

\usepackage{amsfonts,amssymb,mathtools,dsfont,microtype} 
\usepackage[dvipsnames]{xcolor} 

\usepackage{fullpage} 
\usepackage{parskip} 

\usepackage[hyphens]{url} 
\usepackage[linktoc = all, colorlinks, unicode=true]{hyperref} 
\usepackage[capitalise, compress, nameinlink, noabbrev]{cleveref} 
\hypersetup{linkcolor={blue!70!black}, citecolor={green!70!black}, urlcolor={blue!70!black}}

\usepackage[labelsep = period, labelfont = bf, justification = centering]{caption}
\usepackage{float,graphicx,subcaption}
\usepackage{booktabs,makecell}
\usepackage{enumitem}

\usepackage{amsthm,thmtools,thm-restate}

\makeatletter
\@ifundefined{newcounteralias}{}{%
  \renewcommand\thmt@autorefsetup{%
    \@xa\def
    \csname\thmt@envname autorefname\@xa\endcsname
    \@xa{\thmt@thmname}%
  }%
}
\makeatother

\declaretheorem[name = Theorem, numbered = yes, style = plain]{theorem}

\declaretheorem[name = Corollary, numberlike = theorem, style = plain]{corollary}
\declaretheorem[name = Conjecture, numberlike = theorem, style = plain]{conjecture}

\declaretheorem[name = Lemma, numberlike = theorem, style = plain]{lemma}

\declaretheorem[name = Problem, numberlike = theorem, style = plain]{problem}
\declaretheorem[name = Remark, numberlike = theorem, style = definition]{remark}
\crefname{theorem}{Theorem}{Theorems}
\crefname{lemma}{Lemma}{Lemmas}
\crefname{observation}{Observation}{Observations}
\crefname{conjecture}{Conjecture}{Conjectures}
\crefname{claim}{Claim}{Claims}
\crefname{problem}{Problem}{Problems}
\crefname{proposition}{Proposition}{Propositions}
\crefname{corollary}{Corollary}{Corollaries}
\crefname{remark}{Remark}{Remarks}

\DeclarePairedDelimiter{\abs}{\lvert}{\rvert}
\DeclarePairedDelimiter{\Span}{\langle}{\rangle}
\DeclarePairedDelimiter{\ceil}{\lceil}{\rceil}
\DeclarePairedDelimiter{\floor}{\lfloor}{\rfloor}
\DeclarePairedDelimiter{\set}{\lbrace}{\rbrace}

\newcommand*{\eps}{\varepsilon}

\newcommand*{\Z}{\mathbb{Z}}
\newcommand*{\R}{\mathbb{R}}
\newcommand*{\E}{\mathbb{E}}
\newcommand*{\cC}{\mathcal{C}}
\newcommand*{\cE}{\mathcal{E}}

\newcommand*{\Prb}{\mathbb{P}}
\newcommand*{\id}{\mathds{1}}

\DeclareMathOperator{\Aut}{Aut}

\DeclareMathOperator{\Bin}{Bin}

\DeclareMathOperator{\Po}{Po}
\DeclareMathOperator{\val}{val}

\renewcommand*{\le}{\leqslant}
\renewcommand*{\leq}{\leqslant}
\renewcommand*{\ge}{\geqslant}
\renewcommand*{\geq}{\geqslant}
\renewcommand*{\nleq}{\nleqslant}
\renewcommand*{\emptyset}{\varnothing}

\newcommand\defn[1]{{\color{Maroon}\ifmmode#1\else\emph{#1}\fi}}

\title{Reconstructing Groups}
\author{
Paul Balister\footnotemark[1]\and
Freddie Illingworth\footnotemark[2]\and
Alex Scott\footnotemark[1]\and
Youri Tamitegama\footnotemark[3]}

\date{\today}

\begin{document}

\maketitle

\begin{abstract}
Assume that $G$ is an unknown finite group of order~$n$, whose elements are labelled in an unknown order as $g_1,\dots,g_n$.
We successively reveal entries $g_ig_j=g_k$ in its group multiplication table, uniformly at random.
We show that, with probability tending to 1 as $n\to\infty$, the full group table can be 
reconstructed precisely when at least $n-1$ elements of the group have been encountered,
and this occurs after $\frac{n}{3}(\log n+O_P(1))$ queries. 
We also study the online-query model, in which each queried entry may be chosen adaptively from the results of previous queries.
For arbitrary groups, we give an algorithm to reconstruct the group table using $(1+o(1))n$ queries.
For abelian groups, this can be improved to at most $n$ queries, with a randomised algorithm
using $n-\Theta(n/\log n)$ queries with high probability, which is almost best possible. 
\end{abstract}

\renewcommand{\thefootnote}{\fnsymbol{footnote}} 

\footnotetext[1]{Mathematical Institute, University of Oxford, UK (\textsf{\{\href{mailto:paul.balister@maths.ox.ac.uk}{paul.balister},\href{mailto:alexander.scott@maths.ox.ac.uk}{alexander.scott}\}\allowbreak @maths\allowbreak.ox.ac.\allowbreak uk}). Research of AS supported by EPSRC grant EP/X013642/1.}

\footnotetext[2]{Department of Mathematics, University College London, UK (\textsf{\href{mailto:f.illingworth@ucl.ac.uk}{f.illingworth@ucl.ac.uk}}). Research supported by EPSRC grant EP/V521917/1 and the Heilbronn Institute for Mathematical Research.}

\footnotetext[3]{\textsf{\href{mailto:youri.tam@gmail.com}{youri.tam@gmail.com}}.}

\renewcommand{\thefootnote}{\arabic{footnote}} 

\section{Introduction}

Imagine that there is a finite unknown group $G$ of (known) order~$n$,
and we can make queries to its group multiplication table. 
That is, the elements of $G$ are labelled $g_1, \dots, g_n$ in some unknown order and a
query $(i, j) \in \set{1, \dots, n}^2$ returns the $k \in \set{1, \dots, n}$ such that $g_i g_j = g_k$.
Our aim is to reconstruct the entire group table, thus identifying
all the elements of the group, as well as the isomorphism class of the group itself.

First consider the regime where the queries are made independently and uniformly at random (with replacement).
We note that (except in some trivial small order cases\footnote{The exceptions are $C_3$, $C_4$, and $C_2 \times C_2$,
as these are the only groups for which a transposition of two elements can give rise to an automorphism of the group.})
we must encounter at least $n-1$ elements of the group in our queries, either as the input elements $g_i$ or~$g_j$,
or as the output $g_k=g_ig_j$ to a query, as
otherwise we would not be able to distinguish the last two elements.

We will show that this is almost always enough. In particular, with high probability (probability tending to~1
as $n\to\infty$), the group table becomes reconstructable precisely at the point when we have encountered at least
$n - 1$ group elements (\cref{t:random}).

In the online-query regime, we are allowed to specify the queries (and choose which queries to make based upon previous
answers). 
Now, what is the minimum number of queries that are necessary to determine the group table?
When the group is known to be abelian, Zumbr\"{a}gel, Maze, and Rosenthal~\cite{ZMR08} showed that $n$ queries suffice and at least $n - \Theta(n/\log n)$ are required.
We give a deterministic algorithm that uses
$(1 + O(\sqrt{\log \log n/\log n})) \cdot n$ queries for general groups (\cref{t:online}) and $n$ if the
group is known to be abelian (\cref{r:onlinen}).
We also give a randomised algorithm that with high probability (and in expectation) uses $n - \Theta(n/\log n)$ queries in the case when the group is known to be abelian
(\cref{t:onlineabelian}).
Since there is a general lower bound of $n-\Theta(n/\log n)$
(\cref{t:onlinelower}) for randomised algorithms, this last result is best possible up to the constants implicit
in the $\Theta(\cdot)$. We note that in both models we make no claims about the computational complexity of the algorithms, only the number of queries to the group table.

For the online-query version, the closest prior work to our setting is 
Zumbr\"{a}gel, Maze, and Rosenthal's paper~\cite{ZMR08}, which studies recovery of operation tables
of black-box groups and rings in a somewhat more general setting. 
The question is also related to the black-box group model in computational group theory,
initiated by Babai and Szemer\'{e}di~\cite{BSz} and developed further by Babai and Beals~\cite{BB} and others,
though our focus is on query complexity for recovering the full labelled multiplication table
rather than on computation with succinctly encoded group elements.
The problem of identifying the isomorphism class of the group (but not the identities of each element)
from online queries has also been asked before~\cite{MO}.
There are efficient recognition algorithms for several
important families, including abelian groups, finite simple groups of Lie type and symmetric and
alternating groups~\cite{BS2005,BKPS,BLGNPS}, although, as far as we know, the general problem 
of identifying the isomorphism class of a group from online product queries has not been studied in depth.

This paper is organised as follows. \Cref{s:random-reconstruction} contains the proof of our random hitting time result (\cref{t:random}).
\Cref{s:online} treats the online-query model and gives a simple general $2n - 1$
bound (\cref{c:online2n}) on the number of queries needed. \Cref{s:online-improved} improves this bound to $(1 + o(1)) n$ (\cref{t:online}), and
\cref{s:online-abelian} further improves this bound to $n - \Theta(n/\log n)$ when the group is known to be abelian (\cref{t:onlineabelian}).

\paragraph{AI statement.} AI was only used for proofreading.

\section{Reconstructing groups with random queries}\label{s:random-reconstruction}

In this section we prove \cref{t:random} showing that, with high probability, the group table can be reconstructed exactly
at the point where we have encountered at least $n - 1$ group elements. 

We say a labelled group table on $\{g_1,\dots,g_n\}$
is \defn{consistent} if the equation $g_i g_j=g_k$ of every triple queried so far holds in that table.
Call a group table \defn{near} if it agrees with the true group table on greater than a $7/9$-proportion of
entries and call it \defn{far} otherwise. (The threshold $7/9$ is chosen so that a stability theorem
for group homomorphisms, \cref{t:hom}, can be applied to any near table.) 

The proof is then structured as follows, where
all these statements hold with high probability.
First, after $Kn$ (for a large constant $K = K(\eps)$) queries, the number of consistent group tables is at most $n^{3\eps n/2}$
(\cref{l:eps-n}).  Then, after $10 \eps n \log n$ queries, every consistent group table is near
(\cref{l:consistent-all-near}). Finally, if at least $n - 1$ group elements have been encountered, then the only near consistent
table is the true group table (\cref{l:consistent-no-near}). Since it takes $\frac{n}{3}(\log n+O_P(1))$ queries before $n - 1$
group elements have been encountered (\cref{l:hitting-time}), this will imply the hitting time result (\cref{t:random}),
proved at the end of this section.

\subsection{Eliminating far tables}

We begin by proving that after $Kn$ random queries, not many consistent group tables remain. We do this by finding a particularly structured set of queries.

\begin{lemma}\label{l:eps-n}
 For every $\eps \in (0, 1)$ there exists a constant\/ $K=K(\eps)$ such that the following holds.
 If\/ $Kn$ random queries are made to the group table, then with high probability,
 the number of consistent group tables is at most\/ $n^{3\eps n/2}$.
\end{lemma}

\begin{proof}
A group element $g$ is \defn{uniquely involved} in a query $g_ig_j=g_k$ if precisely one of $g_i$, $g_j$, or $g_k$ is equal to~$g$.
We will first show that, with high probability, there is a subset $\set{Q_1,\dots,Q_{\ceil{(1-\eps)n}}}$ of the $Kn$ queries such that each $Q_i$ uniquely involves a group element not involved in $Q_1,\dots,Q_{i-1}$.

For a set $S_0 \subseteq G$ and $g \in G$, let 
\[
\defn{X_g} \coloneqq \abs[\big]{\set{(a, b) \in S_0^2 \colon ab = g }}.
\]
We now show that there is some $S_0$ of size at most $3 \eps n/4$ and such that $X_g \geq \eps^2 n/8$ for all $g \in G$. Choose $S_0 \subseteq G$ by including each group element independently at random with probability $\eps/2$ and independently of all random queries.
Then $X_g$ is a function of the $n$ independent random variables $\id(x \in S_0)$, $x \in G$.
Furthermore, whether or not some $x \in G$ is included in $S_0$ changes the value of $X_g$ by at most 2 (once for a pair $(x, \bullet)$ and once for a pair $(\bullet, x)$).
Each of the $n$ ordered pairs $(a, b) \in G^2$ satisfying $ab = g$ is in $S_0^2$ with probability at least $(\eps/2)^2$ (``at least'' due to the case where $a = b$) and so $\E X_g \geq \eps^2 n/4$. Therefore, McDiarmid's bounded differences inequality~\cite{McDiarmid1989} implies that
\begin{align*}
 \Prb\bigl(X_g \leq \eps^2 n/8\bigr)
 & \leq \Prb\bigl(\E X_g - X_g \geq \eps^2 n/8\bigr) \\
 & \leq \exp\Bigl(-\frac{2 \eps^4 n^2/64}{4n}\Bigr) = \exp\bigl(-\eps^4 n/128\bigr),
\end{align*}
and so a union bound implies that, with high probability, $X_g \geq \eps^2 n/8$ for all $g \in G$. Also note that, with high probability, $\abs{S_0} \leq 3 \eps n/4$. Thus the required $S_0$ does indeed exist.
Fix such a choice of $S_0$ for the remainder of the proof.

Given a partition $(S, R)$ of $G$, we shall call an equation
$g_i g_j = g_k$ with one position in $R$ and the other two in $S$ an \defn{excluded equation}.
We show that, with high probability, for every partition $(S, R)$ of the group such that $\abs{R} \geq \eps n/4$ and $S \supseteq S_0$, there is an excluded equation amongst the $Kn$ queries. 

Fix such a partition $(S, R)$. The number of excluded equations is at least $3 \abs{R}(n - 2 \abs{R})$. Indeed, we choose which value is in $R$ and what it is in $3\abs{R}$ possible ways, and then choose one of the remaining elements from $S$ noting that at most $\abs{R}$ such choices will result in the third element being in~$R$.

If $\abs{R} \leq n/3$, then this is at least $\abs{R} \cdot n \geq \eps n^2/4$. On the other hand, if $\abs{R} > n/3$,
then the number of excluded equations is at least the number of equations with the two input
group elements in $S_0$ and the result in~$R$, which is at least
\[
\sum_{g \in R} X_g \geq \abs{R} \cdot \eps^2 n/8 \geq \eps^2 n^2/24.
\]
Thus at least an $\eps^2/24$-proportion of equations is always excluded. (Note that we needed to include a random $S_0 \subseteq S$ to avoid the possibility that $S$ lies in some subgroup.)
After $Kn$ independent random queries, the probability that none of the queries is an excluded equation for $(S, R)$ is at most $(1 - \eps^2/24)^{Kn} \leq e^{-\eps^2 K n/24} = o(2^{-n})$ provided $K = K(\eps)$ is sufficiently large. Since there are at most $2^n$ partitions $(S, R)$, we indeed have that, with high probability, for every partition $(S, R)$ of the group such that $\abs{R} \geq \eps n/4$ and $S \supseteq S_0$, there is an excluded equation amongst the $Kn$ queries.

Now, starting with $S = S_0$ which has size at most $3 \eps n/4$, we can repeatedly find a query with two elements
in $S$ and one new element from $R = G\setminus S$,
which we then add to~$S$. Moreover, we can continue this until there are
at most $\eps n/4$ elements remaining, so we have at least $(1-\eps)n$ such queries,
each uniquely involving (at least) one new element of~$G$. Thus, with high probability, we have the required set of queries $\set{Q_1, \dots, Q_{\ceil{(1 - \eps) n}}}$.

We use these queries to show that the number of consistent group tables is at most $n^{3\eps n/2}$.
By relabelling the group elements we may and will assume that $g_i$ is uniquely involved in query $Q_i$
($i = 1, \dots, \ceil{(1 - \eps) n}$). Let $R = \set{g_{\ceil{(1 - \eps) n} + 1}, \dots, g_n}$ be the set of remaining
group elements.
Fix a group $H$ of order $n$ and consider the consistent candidate tables whose group is isomorphic to~$H$.
If we specify which value in $H$ each element of $R$ corresponds to, then we have determined the group table
(or found that the group table is invalid). Indeed, $Q_1$ has $g_1$ in one position, and the other two positions
are in~$R$, so $Q_1$ specifies the value in $H$ that $g_1$ corresponds to. Proceeding inductively, $Q_i$ has $g_i$
in one position and the other two positions are in $R \cup \set{g_1, \dots, g_{i - 1}}$ so the value of $g_i$ is specified.
Now, the number of choices for the values of the elements of $R$ is at most $n^{\abs{R}} \leq n^{\eps n}$.
Hence, there are at most $n^{\eps n}$ consistent tables which give a group isomorphic to~$H$.
Finally, McIver and Neumann~\cite{MN87} (see also Pyber~\cite{Pyber93} for a more precise estimate)
proved that the number of non-isomorphic groups of order $n$ is at most $\exp(C (\log n)^3) \ll n^{\eps n/2}$
and so the result follows.
\end{proof}

Next we show that after $10 \eps n \log n$ queries, every remaining consistent group table is near (recall that a table is near if it agrees with the true group table on greater than a $7/9$-proportion of entries).

\begin{lemma}\label{l:consistent-all-near}
 For every $\eps \in (0, 1)$ the following holds with high probability. If\/ $10 \eps n \log n$ queries are made
 to the group table, then every remaining consistent group table is near.
\end{lemma}

\begin{proof}
Let $K = K(\eps)$ be as in \cref{l:eps-n} and so, with high probability, after $Kn$ queries the number of consistent group tables is at most $n^{3 \eps n/2}$. We assume this high probability event holds from now on. 
Consider some group table $X$ that is consistent after the first $Kn$ queries but is far. 
We now focus on the next $9 \eps n \log n$ queries made after the first $Kn$ queries.
Each such query has a probability of at least $\frac{2}{9}$ of making $X$ no longer consistent.
These $9 \eps n \log n$ queries are all independent of the first $Kn$ and of each other. Thus, the probability that $X$ is consistent after these queries is at most
\[
(7/9)^{9 \eps n \log n} \leq e^{-2/9 \cdot 9 \eps n \log n} = n^{-2 \eps n}.
\]
Taking a union bound over the at most $n^{3 \eps n/2}$ consistent group tables shows that the probability that some far group table is still consistent after the $9 \eps n \log n$ queries is at most $n^{-\eps n/2} = o(1)$. Hence, with high probability, no far group table is still consistent after these queries. Finally, note that, provided $n$ is sufficiently large, $Kn + 9 \eps n \log n \leq 10 \eps n \log n$.
\end{proof}

\subsection{Eliminating near tables}

The next lemma estimates when $n - 1$ group elements will have been encountered.

\begin{lemma}\label{l:hitting-time}
 Suppose we reveal entries in the group table uniformly at random and let\/ $T$ be the number of queries made
 at the first time where at least\/ $n-1$ group elements have been encountered. Then, for any fixed\/ $c\in\R$,
 $\Prb(T>\frac{n}{3}(\log n+c))\to \Prb(\Po(e^{-c})>1)=1-e^{-e^{-c}}(1+e^{-c})$
 as $n\to\infty$ \textup{(}uniformly in the choice of\/~$G$\textup{)}.
\end{lemma}

\begin{proof}
Let $X=X_n$ be the number of elements of some group $G=G_n$ of order $n$ that have not been encountered after
$t \coloneqq \frac{n}{3}(\log n+c)$ steps, where we assume $c$ is constant and $n$ is large.
Then $(X)_k \coloneqq X(X-1) \dotsm (X-k+1)$ counts the number of ordered $k$-tuples
of distinct elements that do not intersect the set of group elements that have been encountered
after the $t$ steps. It is a standard result that if $\E[(X)_k]\to\lambda^k$ as $n\to\infty$ for
each fixed~$k$, then $X$ tends in distribution to a Poisson $\Po(\lambda)$ random variable.

Hence fix $k$ and consider the event that none of the queries involves any group
element in a fixed set $S \coloneqq \set{g_{i_1}, \dots, g_{i_k}}$ of $k$ distinct elements.
There are a total of $n^2$ possible queries at each step and only $O(k^2)$ of these
can meet $S$ with multiplicity more than one (i.e., involve two or more elements of $S$
or use an element of $S$ repeatedly). As each $g_{i_j}$ occurs with average multiplicity $3/n$
in each query, there must be $3kn-O(k^2)$ possible queries that involve elements of~$S$.
Thus, the probability that no element of $S$ is encountered after $\floor{t}$ steps is
\begin{align*}
 \bigl(1-(3kn-O(k^2))/n^2\bigr)^{\floor{t}}
 &=\exp\bigl(-3k\floor{t}/n+O(k^2t/n^2)\bigr)\\
 &=\exp\bigl(-3kt/n+O(k^2t/n^2+k/n)\bigr)=n^{-k}e^{-ck}\bigl(1+o(1)\bigr).
\end{align*}
Thus, for any fixed $k$,
\[
 \E[(X)_k]=(n)_k n^{-k}e^{-ck}\bigl(1+o(1)\bigr)
 =e^{-ck}\bigl(1+O(k^2/n)\bigr)\bigl(1+o(1)\bigr)\to(e^{-c})^k,
\]
as $n\to\infty$. Hence $X$ tends in distribution to a $\Po(e^{-c})$ random
variable. The result follows as $T>t$ is equivalent to $X>1$.
\end{proof}

Our next goal is to show that, once $n - 1$ group elements have been encountered, the only near consistent group table is the true group table. We first require the following deterministic result from~\cite{BCLR08,ILY12}. 
To keep this account self-contained, we include its proof.

\begin{theorem}[\cite{BCLR08}]\label{t:hom}
 Let\/ $G$ and\/ $H$ be finite groups and suppose $f\colon G\to H$ is a map such that\/
 $f(xy)=f(x)f(y)$ for more than $\frac{7}{9}\abs{G}^2$ pairs $(x,y)\in G\times G$.
 Then there exists a homomorphism $g\colon G\to H$ such that, for every\/~$a\in G$, there are
 more than $\frac{2}{3}\abs{G}$ values of\/ $x\in G$ such that\/ $g(a)=f(ax)f(x)^{-1}$.
\end{theorem}
\begin{proof}
Fix $a\in G$ and consider the values $h_x\coloneqq f(ax)f(x)^{-1}$ as $x$ runs over~$G$.
Choosing $x$ and $y$ randomly, uniformly and independently from the group~$G$, we have
\[
 \Prb\bigl(h_x=h_y\bigr)=\Prb\bigl(f(ax)f(x)^{-1}=f(ay)f(y)^{-1}\bigr)
 =\Prb\bigl(f(ay)^{-1}f(ax)=f(y)^{-1}f(x)\bigr).
\]
But as $(y,y^{-1}x)$ is uniformly distributed in $G\times G$, and by assumption on~$f$,
\[
 \Prb\bigl(f(y)^{-1}f(x)=f(y^{-1}x)\bigr)=\Prb\bigl(f(y)f(y^{-1}x)=f(y\cdot y^{-1}x)\bigr)>\tfrac79.
\]
Similarly, as $(ay,y^{-1}x)$ is uniformly distributed in $G\times G$,
\[
 \Prb\bigl(f(ay)^{-1}f(ax)=f(y^{-1}x)\bigr)=\Prb\bigl(f(ay)f(y^{-1}x)=f(ay\cdot y^{-1}x)\bigr)>\tfrac79.
\]
Thus, by a union bound, $\Prb(h_x=h_y)>\frac{5}{9}$.

Let $\beta\abs{G}$ be the number of times the most common value $h_*$ of $h_x$ occurs as $x$
varies over~$G$. Then $\Prb(h_x=h_y)\le \beta$ even conditioned on~$y$, so we must have
$\beta>\frac{5}{9}$. But we also have the bound
\[
 \Prb(h_x=h_y)=\Prb(h_x=h_y=h_*)+\Prb(h_x=h_y\ne h_*)\le \beta^2+(1-\beta)^2.
\]
Thus $\beta>\frac{2}{3}$ as $\beta^2+(1-\beta)^2\le \frac{5}{9}$ for $\beta\in[\frac{5}{9},\frac{2}{3}]$.

Now let $g(a)=h_*$ be this most common value of $h_x$ so that, if $x$ is uniformly chosen from~$G$, then
\[
 \Prb\bigl(g(a)=f(ax)f(x)^{-1}\bigr)>\tfrac{2}{3}
\]
for any fixed $a\in G$. Let $a,b\in G$. If $g(ab)=f(abx)f(x)^{-1}$, $g(a)=f(abx)f(bx)^{-1}$
and $g(b)=f(bx)f(x)^{-1}$ then $g(ab)=g(a)g(b)$. Hence if $g(ab)\ne g(a)g(b)$
and $x$ is chosen uniformly at random from~$G$, then $bx$ is also uniformly distributed in $G$ and
\begin{align*}
 1&\le \Prb\bigl(g(ab)\ne f(abx)f(x)^{-1}\bigr)+\Prb\bigl(g(a)\ne f(abx)f(bx)^{-1}\bigr)
 +\Prb\bigl(g(b)\ne f(bx)f(x)^{-1}\bigr)\\
 &<\tfrac13+\tfrac13+\tfrac13=1,
\end{align*}
a contradiction. Hence we deduce that $g(ab)=g(a)g(b)$ for all $a,b\in G$ and so $g$ is a homomorphism.
\end{proof}

We are now ready to show that, once $n - 1$ group elements have been encountered, the only near consistent group table is the true one. 
To motivate the proof suppose that we have a known group structure for $G$ and that we have identified all the elements of a subset $S$ of the elements of~$G$. 
Let $R$ be the remaining unidentified elements.
Then clearly any query that was made that returned an equation $g_ig_j=g_k$ cannot have exactly one of $g_i$, $g_j$, $g_k$ in $R$ and the others in~$S$. 
Indeed, if this were the case, then we could have used this query to identify this element of~$R$. 
The first step in our proof will be to rule out partitions $(S, R)$ with this property.

\begin{lemma}\label{l:consistent-no-near}
    With high probability, once $n - 1$ group elements have been encountered, the only near consistent group table is the true group table.
\end{lemma}

\begin{proof}
We shall define \defn{$\cE$} as the event that once at least $n - 1$ elements have been encountered, for every partition $(S, R)$ with $2\le \abs{R}\le n/3$, there is a query $g_i g_j = g_k$ where exactly one of\/ $g_i, g_j, g_k$ is in~$R$.

We will now show that $\cE$ occurs with high probability. Choose some $w = w(n) \to \infty$ such that $w(n) = o(\log \log n)$. Let $t_- \coloneqq \floor{n/3 \cdot (\log n - w)}$ and $t_+ \coloneqq \ceil{n/3 \cdot (\log n + w)}$. 
Let $T$ be the number of queries made at the first time where at least\/ $n - 1$ elements of $G$ have been encountered. Let \defn{$A$} be the event $\set{T \in [t_-, t_+]}$, which, by \cref{l:hitting-time}, occurs with high probability. For a partition $(S, R)$ with $2 \leq \abs{R} \leq n/3$ define the events
\begin{align*}
    \defn{B_R} & \coloneqq \set{\text{no query amongst the first $T$ queries has exactly one element in $R$}}, \\
    \defn{B_R^-} & \coloneqq \set{\text{no query amongst the first $t_-$ queries has exactly one element in $R$}}, \\
    \defn{C_R^+} & \coloneqq \set{\text{some query amongst the first $t_+$ queries has at least two elements in $R$}}.
\end{align*}
In $C_R^+$ we include the situation where one element of $R$ appears twice in the query.
Note that $\cE^c = \bigcup_R B_R$ and so it suffices to show that, with high probability, no $B_R$ occurs. We first show that $A \cap B_R \subseteq B_R^- \cap C_R^+$. If $T \geq t_-$, then $B_R \subseteq B_R^-$. Since $\abs{R} \geq 2$, amongst the first $T$ queries there is one containing at least one element of $R$ and so, if $B_R$ occurs, then there is a query with at least two positions in $R$. Hence, if $T \leq t_+$, then $B_R \subseteq C_R^+$. In particular,
\[
\Prb(A \cap B_R) \leq \Prb(B_R^- \cap C_R^+).
\]
Let $\defn{r} \coloneqq \abs{R}$. 
Just as in the proof of \cref{l:eps-n}, at least $3r(n - 2r)$ equations involve one element of $R$ and two elements of~$S$. 
In particular,
\[
\Prb(B_R^-) \leq \bigl(1-\tfrac{3r(n-2r)}{n^2}\bigr)^{t_-}.
\]
Furthermore, at most $3r^2$ equations contain at least two elements of $R$. 
Taking a union bound over $i \in \set{1, \dots, t_+}$ of the probability that the $i$th query involves two elements of $R$ and the other queries amongst the first $t_-$ queries do not involve exactly one element of $R$ gives
\[
\Prb(B_R^- \cap C_R^+) \leq t_+ \cdot \tfrac{3r^2}{n^2} \cdot \bigl(1-\tfrac{3r(n-2r)}{n^2}\bigr)^{t_{-} - 1}.
\]
Since $r \leq n/3$, we have $\tfrac{3r(n-2r)}{n^2}\ge \frac{r}{n}$.
Thus, for $r > 3n/\log n$, we have
\[
 \Prb(A \cap B_R) \leq \bigl(1-\tfrac{r}{n}\bigr)^{t_-} \leq e^{-rt_-/n}\le e^{-(1+o(1))n}.
\]
Since there are at most $2^n$ choices for $R$, this implies $\Prb(A \cap \bigcup_{R \colon r > 3n/\log n} B_R) = o(1)$.
Next,
\begin{equation}\label{e:ABRbound}
\tbinom{n}{r} \cdot \Prb(A \cap B_R) \leq \frac{n^r}{r!} \cdot \frac{3r^2 t_+}{n^2} \cdot e^{-3r(n - 2r)(t_{-} - 1)/n^2} \leq \frac{1}{r!} \cdot \frac{3t_+}{n^2} \bigl(3ne^{-3(n - 2r)(t_{-} - 1)/n^2}\bigr)^r
\end{equation}
where we used the fact that $r^2 \leq 3^r$. For $r \leq 3n/\log n$,
\[
3ne^{-3(n - 2r)(t_{-} - 1)/n^2} = 3n e^{-3t_{-}/n + O(1)} = 3n e^{-(\log n - w) + O(1)} = e^{w + O(1)}.
\]
Summing \eqref{e:ABRbound} over $r$ from $r = 2$ to $\floor{3n/\log n}$ implies that $\Prb(A \cap \bigcup_{R \colon 2 \leq r \leq 3n/\log n} B_R)$ is at most $\frac{3t_+}{n^2} \exp(e^{w + O(1)}) = o(1)$ and so $\Prb(A \cap \bigcup_R B_R) = o(1)$. Finally, using \cref{l:hitting-time},
\[
\Prb(\cE^c) = \Prb\Bigl(\bigcup\nolimits_R B_R\Bigr) \leq \Prb(A^c) + \Prb\Bigl(A \cap \bigcup\nolimits_R B_R\Bigr) = o(1),
\]
and so $\cE$ occurs with high probability.

Consider the moment when at least $n - 1$ group elements have been encountered and suppose that $\cE$ occurs.
We finish the proof by showing that deterministically the only near consistent group table is the true group table.

Let $X \coloneqq \set{g_1, \dots, g_n}$.
Let $\circ$ be the group operation on $X$ given by a near consistent table and $\cdot$ be the group operation given by the true group table.
It suffices to show that $\circ$ and $\cdot$ are the same.
Since $\circ$ is given by a near table, the identity map $f \colon (X, \cdot) \to (X, \circ)$ satisfies $f(x \cdot y) = f(x) \circ f(y)$ for more than $7n^2/9$ pairs $(x, y) \in X^2$. 
Thus, by \cref{t:hom}, there is a homomorphism $g \colon (X, \cdot) \to (X, \circ)$ such that, for every $a \in X$, $g(a) = f(a \cdot x) \circ f(x)^{-1}$ for more than $2n/3$ values of $x \in X$.

Suppose that $g(a) = g(b)$. Since $2 \cdot 2n/3 > n$, there is some $x \in X$ such that $f(a \cdot x) \circ f(x)^{-1} = g(a) = g(b) = f(b \cdot x) \circ f(x)^{-1}$  and so $f(a \cdot x) = f(b \cdot x)$. But $f$ is the identity function so $a \cdot x = b \cdot x$ and hence $a = b$. Thus $g$ is an injective homomorphism and so, in fact, a group isomorphism. Now let
\[
\defn{R} \coloneqq \set{a \in X \colon g(a) \neq a}, \qquad \defn{S} \coloneqq X \setminus R.
\]
Fix $a \in R$ and any $x \in X$ such that $g(a) = f(a \cdot x) \circ f(x)^{-1}$. 
Since $a \neq f(a \cdot x) \circ f(x)^{-1}$, we have $a \circ f(x) \neq f(a \cdot x)$ and so the entry in the row for $a$ and column for $x$ differs between the table for $\circ$ and the table for $\cdot$.
For each $a \in R$, there are more than $2n/3$ corresponding $x \in X$ so the number of differences is at least $\abs{R} \cdot 2n/3$.
On the other hand, the number of differences is less than $2n^2/9$ so $\abs{R} < n/3$.

First suppose that $\abs{R} \geq 2$.
Since $\cE$ occurs, there must be some query $g_i \cdot g_j = g_k$ where exactly one of $g_i, g_j, g_k$ is in $R$. Since $g$ is a homomorphism, $g(g_i) \circ g(g_j) = g(g_k)$.
But exactly two of $g_i, g_j, g_k$ are fixed by $g$ and so $g_i \circ g_j \neq g_k$. 
Thus the near table given by $\circ$ is not consistent, a contradiction.
Otherwise $\abs{R} \leq 1$. 
Then $g$ fixes all but at most one element of $X$.
But $g$ is a group isomorphism and hence permutes the elements of $X$ so must fix all elements of $X$.
But then $a \cdot b = g(a \cdot b) = g(a) \circ g(b) = a \circ b$ for every $a, b \in X$ and so $\circ$ and $\cdot$ are the same, as required. 
\end{proof}

We now combine the lemmas of this section to prove our random hitting time result.

\begin{theorem}\label{t:random}
 Suppose that\/ $G$ is an unknown group of \textup{(}known\textup{)} order $n$.
 Make queries uniformly at random. 
 Then, with high probability, the group table can be reconstructed at exactly the moment where at
 least\/ $n - 1$ elements have been encountered.
\end{theorem}

\begin{proof}
    Let $T$ be minimal such that at least $n - 1$ group elements are encountered in the first $T$ queries.
    First suppose that fewer than $T$ queries have been made so there are at least two unencountered elements. 
    If $n \geq 5$, then a transposition of two elements is not a group automorphism and so swapping two unencountered elements produces different group tables and so the group table cannot be reconstructed yet.
    
    With high probability the following all occur:
    \begin{itemize}[noitemsep]
        \item after $n \log n/10$ queries are made every remaining consistent table is near (\cref{l:consistent-all-near}, taking $\eps=1/100$),
        \item $T \geq n \log n/4$ (\cref{l:hitting-time}),
        \item after $T$ queries have been made, the only near consistent group table is the true group table (\cref{l:consistent-no-near}).
    \end{itemize}
    These three bullet points imply that, once $T$ queries are made, the only consistent group table is the true group table and so the group table may be reconstructed. Hence, with high probability, the group table can be reconstructed after $T$ queries and not before.
\end{proof}

\section{Online queries}\label{s:online}

We now turn to the question of how many queries are needed to determine the group table if
the queries can be chosen based on previous answers. In other words, given an oracle that can return the
product of two elements, what is the minimum number of queries an algorithm would need to completely
determine the group table of a group $G$ of order~$n$? 
Zumbr\"agel, Maze and Rosenthal \cite[Lemmas 6--7]{ZMR08} give a lower bound for deterministic reconstruction algorithms for any fixed group.
We reprove this here and extend to a corresponding bound for randomised algorithms, which follows by averaging over the internal randomness.
Let \defn{$\Aut(G)$} denote the group of automorphisms of~$G$.

\begin{theorem}\label{t:onlinelower}
    Let\/ $G$ be a known group of order $n \geq 2$ and\/ $R$ be a randomised algorithm determining the group table of\/~$G$.
    The expected number of queries made by~$R$, on a uniformly random group table for~$G$,
    is at least\/ $\log_n(n!/\abs{\Aut(G)}) \geq n - \frac{n}{\log n} - \frac{\log n}{\log 2}$.
\end{theorem}

\begin{proof}
    Each permutation of the elements of $G$ gives a group table for $G$, and two permutations give the same table if and only if they differ by an automorphism of $G$. Thus there are $n!/\abs{\Aut(G)}$ possible tables each corresponding to $\abs{\Aut(G)}$ permutations.

    We first show the result for every deterministic algorithm $D$. Consider the decision tree $T_D$ for $D$: each vertex is labelled by the non-empty set of group tables consistent with the queries made already. Each vertex has at most $n$ children (corresponding to the possible answers to the current query). The algorithm stops when it reaches a vertex whose label has size 1 -- these are the leaves of $T_D$. Since the label of the root has size $n!/\abs{\Aut(G)}$ and the label of a non-leaf vertex is the union of the labels of its children, $T_D$ has $n!/\abs{\Aut(G)}$ leaves. The expected number of queries made by $D$ is the average depth of a leaf in $T_D$. Now, $T_D$ has $n!/\abs{\Aut(G)}$ leaves and each vertex has at most $n$ children so, by a standard application of Kraft's inequality, the average depth of a leaf is at least $\log_n(n!/\abs{\Aut(G)})$, as desired.
    
    Now consider some randomised algorithm $R$. Fixing the internal random bits in $R$ gives a deterministic algorithm whose expected number of queries is at least $\log_n(n!/\abs{\Aut(G)})$. Averaging over the random bits shows that the expected number of queries made by $R$ is at least $\log_n(n!/\abs{\Aut(G)})$.
    
    Finally, note that $G$ can be generated by at most $\log_2 n = \log n/\log 2$ elements and an automorphism is determined by its value on these elements. Hence $\abs{\Aut(G)} \leq n^{\log n/\log 2}$. Also $n! \geq (n/e)^n$ and so
    \begin{align*}
    \log_n(n!/\abs{\Aut(G)}) & = \log(n!/\abs{\Aut(G)})/\log n \\
    & \geq (n \log n - n - (\log n)^2/\log 2)/\log n \\
    & = n - n/\log n - \log n/\log 2. \qedhere
\end{align*}
\end{proof}

To obtain a general upper bound, we start with
several lemmas. The first allows us to identify cyclic subgroups.

\begin{lemma}\label{l:cyclic}
 Let\/ $G$ be an unknown finite group. Then we can deterministically identify some 
 cyclic subgroup $A$ of\/ $G$ and its group table in $\abs{A}$ queries. If we have already
 identified a proper subgroup $B<G$ together with its group table, then we can
 identify some cyclic subgroup $A\nleq B$ and its group table in $\abs{A\cup B}-\abs{B}$ additional queries.
\end{lemma}
\begin{proof}
For the first part, pick any element~$a\in G$. Then query $a^2=a\cdot a$, $a^3=a^2\cdot a$, etc.,
until $a^{r+1}=a$. This takes $r$ queries to reconstruct the cyclic subgroup
$A \coloneqq \Span{a} = \set{1=a^{r},a,a^2,\dots,a^{r-1}}$ of order~$r$.

For the second part, since the elements of $B$ are known, we may pick some $a\notin B$.
Carry out the queries $a^2=a\cdot a$, $a^3=a\cdot a^2$, \dots, until we find the smallest $r$ such
that $a^r \in B$ (this takes $r-1$ queries, the same as the number of new elements found).
Then $a^k \in B$ if and only if $r \mid k$. 
Note that since we know the identity of $a^r$ and the group table of~$B$, we know the identity
of $a^k$ for all $r \mid k$ and we know the order of~$a$.
Continue to determine the identity of those $a^k$ with $r \nmid k$ (making queries $a \cdot a^r$,
$a \cdot a^{r+1}$, \dots, but skipping over any that give the answer $a^k$ for $r \mid k$, which
we already know from the group table for~$B$).
Note that the answers to these queries are exactly the remaining powers of $a$ that are not in~$B$.
The number of queries made so far is therefore $\abs{A} - \abs{A\cap B}=\abs{A\cup B}-\abs{B}$,
where $A\coloneqq\Span{a}$, and the group table of $A$ is now known.
\end{proof}

Suppose that $A$ and $B$ are two subgroups of a group $G$ and we know the group tables of $A$ and~$B$.
We wish to make some queries to explore the subgroup $\Span{A \cup B}$ of $G$ generated by $A$ and~$B$.
A \defn{word} is a finite string $w = w_1 w_2 \dots w_t$ where every \defn{letter} $w_i$ is an element of $A \cup B$. 
The \defn{length} of $w$, denoted \defn{$\abs{w}$}, is $t$, the number of letters in~$w$. 
The \defn{value} of $w$, denoted \defn{$\val(w)$}, is the element of $G$ to which the product given by the word evaluates.
A word is \defn{alternating} if $w_i \in A$ for all odd $i$ and $w_i \in B$ for all even $i$ or vice versa.
An alternating word is \defn{$A$-starting} if $w_i \in A$ for odd $i$ and $w_i\in B$ for even $i$,
and is \defn{$B$-starting} otherwise. 

Assuming that we already know the group tables of $A$ and $B$, here is an algorithm for exploring $\Span{A \cup B}$. 

\paragraph{Exploration algorithm.} For each value of $k=2,3,\dots$ in turn, make queries identifying the
value of each alternating word of length $k$, skipping those queries to which the answer is already known
(i.e., known to be equal to either a specific element of $A$ or $B$ or the result of a specific previous query).

Note that we can make every length $k$ query we need by querying the product of an appropriate word of length $k-1$
(which we already know due to the order in which we are making the queries) with an appropriate element of $A \cup B$.

We record some observations about this algorithm. 

\begin{lemma}\label{l:alg}
 For every positive integer $k$, once the algorithm has made all its queries of length less than~$k$\textup{:}
 \begin{enumerate}[noitemsep,label=\textup{(\alph{*})}]
  \item\label{l:val-k} the value of every word of length less than $k$ is known\textup{;}
  \item\label{l:val-AA} for every pair of alternating $A$-starting words of length $k$,
  it is known if their values are the same or different and similarly for every pair of alternating $B$-starting words\textup{;}
  \item\label{l:val-Ak} for every alternating word $x$ of length $k$ and every word $y$ of length less than $k$, it is known whether $x$ and $y$ have the same value\textup{;} in particular, if they are equal, then the value of $x$ is known\textup{;}
  \item\label{l:val-id} for every word of length less than $2k$, it is known if its value is the identity.
 \end{enumerate}
\end{lemma}
\begin{proof}
Suppose that the algorithm has just finished making all its queries of length less than~$k$.
    
\ref{l:val-k} Let $w$ be a word of length less than~$k$. As we know the group tables of $A$ and $B$, we can replace any consecutive
pair of letters both from $A$ or both from $B$ with their product, reducing the length of the word.
Repeating this process until there are no such consecutive pairs reduces the word to an alternating
word $w'$ with the same value and with length less than~$k$. Since we know the value of $w'$, we know the value of~$w$.

\ref{l:val-AA} Let $x = x_1 \dots x_k$ and $y = y_1 \dots y_k$ be two alternating $A$-starting words of length~$k$.
Note that $x_k$ and $y_k$ are either both in $A$ or both in~$B$. Now $\val(x) = \val(y)$ if and only if
$\val((y_1^{-1}x_1)x_2\dots x_{k-1}) = \val(y_2\dots y_{k-1}(y_kx_k^{-1}))$.
Since we know the group tables of $A$ and~$B$, we know the value, $z_1$, of $y_1^{-1}x_1$ and the value, $z_k$,
of $y_kx_k^{-1}$. Thus, we know that $\val(x) = \val(y)$ if and only if
$\val(z_1x_2\dots x_{k-1}) = \val(y_2\dots y_{k-1}z_k)$. But $z_1x_2\dots x_{k-1}$ and $y_2\dots y_{k-1}z_k$
are words of length $k-1$ and so we know their values and, in particular, if those values are equal.
By symmetry, the argument holds if $x$ and $y$ are both $B$-starting words.

\ref{l:val-Ak} Let $x = x_1\dots x_k$ be an alternating word of length $k$. Let $y$ be a word of length less than $k$. Our proof of \ref{l:val-k} implies that there is an alternating word $y'$ of length less than $k$ where we know that $\val(y) = \val(y')$.
Let $y' = y_1\dots y_t$ ($t<k$).
First suppose that $t\leq k-2$. We know that $\val(x) = \val(y)$ if and only if $\val(x) = \val(y')$ if and only if 
$\val(x_2 \dots x_k) = \val(x_1^{-1} y_1\dots y_t)$.
But $x_2\dots x_k$ and $x_1^{-1}y_1\dots y_t$ are both words of length less than $k$ and so, by \ref{l:val-k}, we know whether their values are equal, as desired. 
Next suppose that $t = k-1$. Since $t$ and $k$ are of opposite parity and $x$, $y'$ are both alternating,
either $x_1$ and $y_1$ are both in $A$; $x_1$ and $y_1$ are both in $B$; $x_k$ and $y_t$ are both in $A$;
or $x_k$ and $y_t$ are both in~$B$. We will suppose that the first outcome occurs (the others are analogous).
Now, we know that $\val(x) = \val(y)$ if and only if $\val(x) = \val(y')$ if and only if $\val(x_2\dots x_k) = \val\bigl((x_1^{-1}y_1) y_2 \dots y_t\bigr)$. 
Since we know the multiplication table of~$A$, we know the value, $z_1$, of $x_1^{-1}y_1$.
Thus we know that $\val(x) = \val(y)$ if and only if $\val(x_2 \dots x_k) = \val(z_1 y_2 \dots y_t)$.
But $x_2 \dots x_k$ and $z_1 y_2 \dots y_t$ are words of length $t=k-1$ and so, by \ref{l:val-k}, we know whether their values are equal, as required. The `in particular' part follows from \ref{l:val-k} since we know the value of $y$.

\ref{l:val-id} By \ref{l:val-k} we may assume without loss of generality that the word $w=w_1\dots w_\ell$
is alternating of length $\ell$, where $k\le \ell<2k$. Then $\val(w)=1$ if and only if
$\val(w_1\dots w_k)=\val(w_\ell^{-1}\dots w_{k+1}^{-1})$, which is known by \ref{l:val-Ak}
as $w_\ell^{-1}\dots w_{k+1}^{-1}$ is of length less than~$k$.
\end{proof}

\Cref{l:alg} quickly gives the following.

\begin{lemma}\label{l:sgrps-to-gen}
 Let\/ $G$ be an unknown group and\/ $A, B \le G$ be subgroups whose group tables are known.
 Suppose the above exploration algorithm is run. Then the algorithm terminates
 and results in the group table of\/ $\Span{A\cup B}$ being determined within
 at most\/ $2(\abs{\Span{A \cup B}} - \abs{A \cup B})$ additional queries. 
\end{lemma}
\begin{proof}
Apply the exploration algorithm. Note that the answer to each query is in $\Span{A\cup B}$.
Furthermore, by \cref{l:alg}\ref{l:val-Ak} with $k\ge2$, we never make a query whose answer is in $A \cup B$.
Thus, the answer to every query lies in $\Span{A\cup B}\setminus(A \cup B)$.
Conversely, if $g\in \Span{A\cup B}\setminus(A \cup B)$ then $g$ can be written as the value of a word of
finite length, so will eventually be returned as a value of some query in the exploration algorithm.
As every product $g\cdot h$, $g,h\in\Span{A\cup B}$ is the value of the word obtained by concatenating a
word evaluating to $g$ with one evaluating to $h$, the exploration algorithm will eventually
determine this product. As the group table of $\Span{A\cup B}$ is finite, the algorithm
will terminate and at this point the group table of $\Span{A\cup B}$ will be completely determined.

It remains to show that each $g\in\Span{A\cup B} \setminus (A\cup B)$ can be the answer to
at most two queries.
Suppose therefore that the algorithm queries distinct alternating words $x$, $y$, $z$ all of which have value~$g$.
If two of the words have different lengths, say $\abs{x} < \abs{y}$, then
\cref{l:alg}\ref{l:val-Ak} implies that the value of $y$ is known before we query~$y$, which is a contradiction.
Thus, we may assume that all three words have the same length. 
If two of the words, say $x$ and~$y$, are $A$-starting,
\Cref{l:alg}\ref{l:val-AA} implies that, before either $x$ or $y$ is queried, we already know that
$\val(x) = \val(y)$. In particular, the algorithm only queries one of $x$ or $y$, a contradiction.
Thus, at most one of the words is $A$-starting. Similarly, at most one of the words is $B$-starting.
This contradicts the fact that all three words are distinct, as required.
\end{proof}

The following gives an upper bound of $2n-1$ on the number of queries required.
We will improve this to $(1+o(1))n$ in \cref{s:online-improved}.

\begin{corollary}\label{c:online2n}
 Let\/ $G$ be an unknown group of known order~$n$. The group table of\/ $G$ can be determined within $2n-1$ queries.
\end{corollary}
\begin{proof}
By \cref{l:cyclic} we can determine the group table of some subgroup $C$ in $\abs{C} \le 2\abs{C}-1$ queries.
We will show that if the group table of some proper subgroup $B < G$ is known in at most $2\abs{B}-1$ queries,
then the group table of some $B'$ with $B < B' \leq G$ can be determined within $2\abs{B'} - 1$ queries.
Applying this repeatedly starting from $B=C$ until we reach $B'=G$ will recover the group table of $G$ in $2n-1$ queries.

Suppose then that the group table of $B<G$ is known in at most $2\abs{B}-1$ queries.
By \cref{l:cyclic}, we can determine the group table of some cyclic subgroup $A \nleq B$ in $\abs{A\cup B}-\abs{B}$
additional queries. By \cref{l:sgrps-to-gen}, the group table of $B' \coloneqq \Span{A\cup B}$
can be determined in a further $2(\abs{B'}-\abs{A\cup B})$ queries. Overall, the number of queries used is at most
\[
 (2\abs{B}-1)+(\abs{A\cup B}-\abs{B})+2(\abs{B'}-\abs{A\cup B})
 \le 2\abs{B'} -1.\qedhere
\]
\end{proof}

\begin{remark}\label{r:onlinen}
 On closer inspection, we see that the proof of \cref{l:sgrps-to-gen} actually shows that
 all queries made in the exploration algorithm give values in $\Span{A\cup B}\setminus(A\cup B)$,
 and each element of\/ $\Span{A\cup B}\setminus (A\cup B)$ is returned as the value of either one
 or two such queries. Hence the exploration algorithm takes $\abs{\Span{A\cup B}} - \abs{A\cup B}+c$ queries,
 where $c$ is the number of \defn{collisions}: words queried in the exploration algorithm whose
 value is the same as a previous query. 
 It follows from our proof of \cref{l:sgrps-to-gen} that if $w$ is a collision, then there is a unique earlier
 query $w_{\text{col}}$ whose value is the same as $w$ and this earlier query has the same length as $w$ and is of the opposite
 starting-type to $w$ (it is $B$-starting if $w$ is $A$-starting or $A$-starting if $w$ is $B$-starting).
 Combining the bound $\abs{\Span{A\cup B}} - \abs{A\cup B}+c$ with the argument in \cref{c:online2n} gives a total
 number of $n+c$ queries to determine
 the group table of~$G$, where $c$ is now the total number of collisions occurring in all exploration steps.
 In the next section we shall show how to ensure that $c=o(n)$. 
 A simple case is when $G$ is known to be abelian, as we can trivially rewrite every alternating
 word of length $k\ge2$ as, say, an $A$-starting word of at most the same length.
 Hence $c=0$ and so we need at most $n$ queries (see also~\cite[Prop.~10]{ZMR08}).
 We shall improve this to $n - \Theta(n/\log n)$ in \cref{s:online-abelian}.
\end{remark}

\section{Improved algorithm for general groups}\label{s:online-improved}

In this section we prove \cref{t:online} which improves the bound in \cref{c:online2n} from $2n-1$ to $(1+o(1))n$.
We first note that if we ever encounter a subgroup $H$
with both $\abs{H}$ and $\abs{G:H}$ large, then we can significantly reduce the number of remaining queries needed.

\begin{lemma}\label{l:finish}
 Let\/ $G$ be an unknown group of \textup{(}known\textup{)} order $n$ and let\/ $H$ be a subgroup of\/ $G$ that can be generated by $k$ elements.
 Suppose the group table for $H$ is known. Then the group table of $G$ can be reconstructed in at
 most\/ $n-\abs{H}+(k+4)n/\abs{H}$ additional queries.
\end{lemma}
\begin{proof}
We first inductively construct left cosets $g_iH$ by setting $g_1=1$ and for $i\ge 2$ 
choosing $g_i$ to be any element not in $\bigcup_{j<i}g_jH$ and querying $g_i\cdot h$ for all $h\in H$.
Thus in $n-\abs{H}$ queries we have identified every element of $G$ as a product $g_ih$
for some $1\le i\le \abs{G:H}$ and $h\in H$. 
Since the group table of $H$ is known, we can identify $k$ elements, $h_1, \dots, h_k$, that generate~$H$.
By querying the products $h_i\cdot g_j$ for $1\le i\le k$
and $1\le j\le \abs{G:H}$, we can determine all
products $hg_i$ for $h\in H$. Indeed, knowing the group table for $H$ allows us
to write each $h$ as a product of the generators $h_j$, and as we can express each $h_jg_i$ in
the form $g_{i'}h'$, we can `move' the $g_i$ through all terms in $h$ to obtain $hg_i$ in the form $g_{i''}h''$
for some $i''$ and $h''\in H$. This step uses a total of $k\abs{G:H}$ queries,
and we have now identified every element of $G$ as a product $g_ih$ and identified
all products $gh$ and $hg$ with $h\in H$, $g\in G$. In particular, we can also determine a list of right coset representatives $g'_1, \dots, g'_{\abs{G : H}}$ for $H$.

Now pick some $x \notin H$. If we query all products $x \cdot g_i$ and $g'_i\cdot x$ we can,
in $2\abs{G:H}$ queries, determine all products $xg$ and $gx$ for $g\in G$.
Indeed, we already know how to write each group element $g$ in the form $g_i h$ or $h' g'_j$ ($h, h' \in H$),
and we know how to multiply by elements of $H$ on both the left and right. The maps $g \mapsto xg$ and $g \mapsto gx$ are now known permutations and so their inverse permutations $g \mapsto x^{-1} g$ and $g \mapsto g x^{-1}$ are also known. Hence we can determine all products $x^{-1} g$ and $gx^{-1}$ for $g \in G$.

Let $H' \coloneqq \Span{H \cup \set{x}}$. From the previous paragraph we can reconstruct all products $h'g$, $gh'$ with $h' \in H'$, $g \in G$ (and so also reconstruct the group table of $H'$). Indeed, every element $h' \in H'$ is a product of $x$'s, $x^{-1}$'s, and elements of $H$ and we know how to multiply by $x$, by $x^{-1}$, and by elements of $H$ on both the left and right. 

In particular, we have gone from knowing the left and right products of elements of $H$ with elements of $G$ to knowing the left and right products of elements of $H'$ with elements of $G$ in $2 \abs{G : H}$ queries. We can repeat this process to enlarge $H'$ until we have $H' = G$.
The total number of queries in this step is at most
\[
 2\abs{G:H}+2\abs{G:H'}+\dotsb \le 4\abs{G:H},
\]
as the sizes of the subgroups increase by at least a factor of two at each stage.
Thus in a total of at most
\[
 (n-\abs{H})+k\abs{G:H}+4\abs{G:H}= n-\abs{H}+(k+4)n/\abs{H}
\]
additional queries, we have determined the entire group table of~$G$.
\end{proof}

Our strategy will be, as in \cref{s:online}, to identify the group table of larger and larger subgroups of~$G$,
at each stage replacing a subgroup $B$ and a new cyclic subgroup $A\nleq B$ with $B' \coloneqq \Span{A\cup B}$.
If at any stage we encounter a subgroup which is large, but also of large index, we can finish
off by applying \cref{l:finish}. The problem is that we could have both $A$ and $B$ small, but $\abs{B'}$ close
to~$n$. We shall show that in this case, the exploration algorithm either runs efficiently with relatively few collisions,
and so using not much more than one query for each new element found, or we can fairly quickly identify an element $x$ of large
order. In this case, using \cref{l:cyclic} to identify $\Span{x}$ and \cref{l:finish} to finish, we are able
to complete the group table of $G$ in not much more than $n$ queries.

Recall that the exploration algorithm typically takes one query to reveal one new group element. The
queries which do not reveal new group elements are collisions, discussed in \cref{r:onlinen}.
Recall, an alternating word $w$ is a \defn{collision} if it is queried by the exploration algorithm,
but its value is the same as a previously queried word $w_\text{col}$. This previous word will
be of the same length as $w$ but of opposite starting type. 
Our aim is to bound the number of collisions that can occur.

To this end, fix an integer $k$ and define a \defn{$k$-pre-clock} $c=(c_1,c_2,\dots,c_{2k})$ as a sequence of $2k$
elements of $A\cup B$, with the $c_i$ alternating between elements of $A$ and~$B$, up to cyclic permutation of the~$c_i$. 
In other words $(c_{i+1},\dots,c_{2k},c_1,\dots,c_i)$ is considered the same pre-clock as~$c$, and the word
$c_{i+1}\dots c_{2k}c_1 \dots c_i$ is alternating for all~$i$.
We will consider all indices mod~$2k$, so, for example, we regard $c_{2k+1}$ as the same as~$c_1$.

Define a \defn{$k$-clock} as a $k$-pre-clock $c=(c_1,c_2,\dots,c_{2k})$ where $\val(c_1 c_2 \dots c_{2k}) = 1$.
Note that $\val(c_1 c_2 \dots c_{2k}) = 1$ is equivalent to $\val(c_{i+1} \dots c_{2k} c_1 \dots c_i) = 1$ for each~$i$,
so this product condition does not depend on which cyclic permutation of the elements of $c$ we use.

For a $k$-pre-clock $c$, define $\defn{H(c)} \coloneqq \set{\val(c_{i+1}\dots c_{i+k}):i\in \Z/2k\Z}$ to be the set
of all products of $k$ cyclically consecutive elements of~$c$.
Note that if $c$ is actually a clock and $x = \val(c_{i+1} \dots c_{i+k}) \in H(c)$ then
$x^{-1} = \val(c_{i+k+1} \dots c_{i+2k}) \in H(c)$.

The idea behind the proof is that a collision between two alternating words of the same length gives a cyclic relation,
which we encode as a clock by concatenating the colliding word with the inverse of the previous word giving the same value.
The sets $H(c)$ record the possible midpoint values around this relation. If too many collisions occur, many disjoint sets related to $H(c)$ must be large; otherwise a short repeated pattern produces an element of large order,
allowing us to finish using \cref{l:finish}.

We now give a number of lemmas relating clocks and collisions to the exploration algorithm given above.

\begin{lemma}\label{l:clocks}
 Suppose that the exploration algorithm has made all its queries of length less than~$k$.
 Suppose further that\/ $c$ is known to be a $k$-clock.
 Then for every $k$-pre-clock\/~$d$, we can determine whether or not\/ $H(d) \cap H(c)$ is empty and,
 furthermore, if\/ $H(d) \cap H(c)\ne\emptyset$, we can determine whether or not\/ $d$ is a clock.
\end{lemma}
\begin{proof}
Let $c = (c_1, \dots, c_{2k})$. Since $c$ is known to be a clock, we know that
$\val(c_{2k}^{-1} \dots c_{k+1}^{-1}) = \val(c_1 \dots c_k)$. We emphasise that we might not know what this
common value is. Note that one of the words $c_1 \dots c_k$ and $c_{2k}^{-1} \dots c_{k+1}^{-1}$ is $A$-starting
and the other is $B$-starting. Since all queries of length less than $k$ have been made, \cref{l:alg}\ref{l:val-AA} implies that,
for every alternating word of length~$k$, we know if its value is the same as the value of $c_1 \dots c_k$.
Thus, for every $k$-pre-clock $d$, we know whether $\val(c_1 \dots c_k) \in H(d)$. 
By cyclic symmetry this implies we can determine whether or not $H(d)\cap H(c)$ is empty.

If $H(d)\cap H(c)$ is non-empty, then without loss of generality, we know that $\val(c_1 \dots c_k) \in H(d)$.
We may write $d = (d_1, \dots, d_{2k})$ where, without loss of generality, we know that
$\val(d_1 \dots d_k) = \val(c_1 \dots c_k)$.
The word $d_{2k}^{-1} \dots d_{k+1}^{-1}$ has length $k$ and is alternating so we know whether
$\val(d_{2k}^{-1} \dots d_{k + 1}^{-1})$ equals $\val(c_1 \dots c_k)$ and hence whether or not $d$ is a clock, as claimed.
\end{proof}

Define an equivalence relation $\defn{\sim}$ on $k$-clocks as the transitive closure of the relation $\sim_1$
where $c\sim_1 d \Leftrightarrow H(c) \cap H(d) \neq \emptyset$. Let $\defn{\hat{H}(c)} \coloneqq \bigcup_{d \sim c} H(d)$.
Note that, for any two $k$-clocks, $c$ and $d$, the sets $\hat{H}(c)$ and $\hat{H}(d)$ are either equal
or disjoint with equality if and only if $c \sim d$.

\begin{corollary}\label{c:clocks}
 Suppose the exploration algorithm has made all its queries of length less than~$k$.
 Suppose further that\/ $c$ is known to be a $k$-clock.
 Then we can identify every clock\/~$d$ which is $\sim$-equivalent to~$c$.
\end{corollary}
\begin{proof}
Consider the auxiliary graph where the vertices are $k$-clocks and two $k$-clocks, $c$ and $d$, are adjacent
if $H(c) \cap H(d) \neq \emptyset$. Note that the connected components of this graph are the $\sim$-equivalence classes.
We have just shown that if the algorithm has made all its queries of length less than $k$ and $c$ is known to be a $k$-clock,
then we can determine which $k$-pre-clocks are actually $k$-clocks that neighbour $c$ in this auxiliary graph.
In particular, if $c$ is known to be a $k$-clock, then we can determine the connected component of the auxiliary graph
that contains $c$, i.e.\ we can determine all $k$-clocks $d$ satisfying $d \sim c$.
\end{proof}

We now associate to each collision $w$ of length $k$ a particular $k$-clock. For a collision $w$, let $w_\text{col}$
be the unique word queried before $w$ satisfying $\val(w_\text{col}) = \val(w)$. As noted in \cref{r:onlinen},
$w_\text{col}$ also has length $k$ and is of the opposite starting-type to~$w$.
In particular, writing $w = c_1 \dots c_k$ and $w_\text{col} = c_{k+1} \dots c_{2k}$, the cyclic sequence
$(c_1,\dots, c_k, c_{2k}^{-1},\dots, c_{k + 1}^{-1})$ is a $k$-clock, which we denote by~$\defn{c_w}$.

\begin{lemma}\label{l:cb1}
 Suppose in the exploration algorithm, the length $k$ word $w$ is a collision. Then before the
 value of $w$ is queried, $c_w$ is not known to be a clock.
\end{lemma}
\begin{proof}
Let $w=c_1 \dots c_k$ be a collision of length $k$ with value equal to a value of a previously
queried word $w_\text{col}= c_{k+1} \dots c_{2k}$, then $c_w=(c_1,\dots,c_k,c_{2k}^{-1},\dots,c_{k+1}^{-1})$.
If, before the algorithm queries $w$, we know that $c_w$ is a clock, then we know that $w$ has the same value
as $w_\text{col}$. However, the value of $w_\text{col}$ is already known and so the algorithm would not query~$w$,
a contradiction.
\end{proof}

\begin{lemma}\label{l:cb2}
 Suppose in the exploration algorithm, the length $k$ words $w$ and $w'$ are different collisions.
 Then $c_w\not\sim c_{w'}$. 
\end{lemma}
\begin{proof}
Suppose $w$ and $w'$ are two collisions. Without loss of generality we can assume that $w$ is queried before~$w'$.
Then immediately after querying $w$, we know that $\val(w)=\val(w_\text{col})$ and so $c_w$ is a clock.
Suppose $c_w\sim c_{w'}$. Then by \cref{c:clocks} we would know that $c_{w'}$ is a clock
before querying $w'$. By \cref{l:cb1}, this contradicts the assumption that $w'$ is a collision.
Hence $c_w\not\sim c_{w'}$. 
\end{proof}

\begin{lemma}\label{l:cb3}
 Suppose that in the exploration algorithm, the length $k$ word\/ $w$ is a collision. 
 Then every element of\/ $\hat{H}(c_w)$ appears as the answer to some query of a length $k$ word
 made by the algorithm. Moreover, apart from $\val(w)$, none of these is the value of a collision. 
\end{lemma}
\begin{proof}
Suppose, towards a contradiction, that there is some $x \in \hat{H}(c_w)$ which never appears as the answer
to a query of length $k$ made by the algorithm.
Since $x \in \hat{H}(c_w)$, there are alternating words of length $k$ whose values are~$x$. 
Since none of these words are queried, $x$ must be the value of a word of length at most $k-1$.
Since $x \in \hat{H}(c_w)$, there is some $c \sim c_w$ with $x \in H(c)$. 
We may write $c = (c_1, \dots, c_{2k})$ where $x = \val(c_1 \dots c_k)$. Note also that
$x = \val(c_{2k}^{-1} \dots c_{k+1}^{-1})$. Since $x$ is the value of some word of length at most $k-1$,
\cref{l:alg}\ref{l:val-Ak} implies that, once all queries of length less than $k$ are made, we know the values
of $c_1 \dots c_k$ and $c_{2k}^{-1} \dots c_{k+1}^{-1}$. In particular, we know that $c$ is a $k$-clock and
hence that $c_w$ is a $k$-clock by \cref{c:clocks}. This contradicts \cref{l:cb1} as $c_w$ is known to
be a clock before $w$ is queried.

For the last part, note that if $x=\val(w')$ for some collision $w'$, then $w'$ would be of length~$k$.
Indeed, by the above it cannot be of length less than $k$, and if the length of $w'$ were more than $k$
then the value of $w'$ would be known once all length $k$ queries had been done, contradicting the
assumption that $w'$ is queried. But if $w'$ is of length $k$ then $x\in H(c_{w'})$, so
$H(c_{w'})\cap H(c)\ne\emptyset$ and $c_{w'}\sim c_w$, contradicting \cref{l:cb2}.
\end{proof}

The following is our key technical lemma in the proof of \cref{t:online}.

\begin{lemma}\label{l:online-technical}
 Let\/ $s \ge 1$ be a real number, $G$ be an unknown group, and\/ $A,B \le G$ be subgroups whose group tables are known.
 Run the exploration algorithm until it has made all its queries of length at most\/~$2s^2$.
 Either we have found a word of length at most $2s$ whose value has order greater than~$s$,
 or running the exploration algorithm to its conclusion recovers the group table of\/ $\Span{A \cup B}$
 within a further $(1 + \frac{1}{s}) \cdot \abs{\Span{A \cup B}}$ queries \textup(in addition to the
 queries needed to determine all words of length at most~$2s^2$\textup).
\end{lemma}
\begin{proof}
Suppose that the exploration algorithm has run until it has made all its queries of length at most~$2s^2$.
Let $w$ be a word of length at most~$2s$. For every positive integer $t \leq s$, the concatenation of
$t$ copies of $w$ is a word of length at most $2s^2$ and so its value is known by \cref{l:alg}\ref{l:val-k}.
Now $\val(w)$ has order greater than $s$ if and only if none of the values of these concatenations is the identity.
Hence, we can determine if there is a word of length at most $2s$ whose value has order greater than~$s$.
Thus, for the rest of this proof we may and will assume that there is no such word and so we continue
running the exploration algorithm to completion (we know it will finish by \cref{l:sgrps-to-gen}).
It suffices to show that, for each integer $k > 2s^2$, of all the values of words of length $k$ that are queried by the algorithm,
at most a $1/s$-proportion are values of collisions. At most $\abs{\Span{A\cup B}}$ elements of $\Span{A\cup B}$ remain
to be determined, so if at most a proportion $1/s$ are values of collisions (being answers to two queries) and the rest are not
(so are answers only to one query), the total number of queries used is at most $(1 + \frac{1}{s}) \cdot \abs{\Span{A \cup B}}$.

We will now show that, for $k > 2s^2$, if $w$ is a collision of length $k$, then $\abs{\hat{H}(c_w)} \geq s$.
Suppose, towards a contradiction, that there is some collision $w$ of length $k$ satisfying $\abs{\hat{H}(c_w)} < s$.
Order the elements of $A \cup B$ arbitrarily. This induces a lexicographic order, \defn{$<_{\textup{lex}}$} on words
over $A \cup B$ of each fixed length. It also induces a lexicographic order on $k$-clocks (each clock
ordered according to its lexicographically minimum cyclic reordering). Let $c$ be the lexicographically minimum clock
with $c \sim c_w$ and let its lexicographically minimum cyclic ordering be $c = (c_1,c_2,\dots,c_{2k})$.
Let $x_i = \val(c_{i+1}\dots c_{i+k})$, $i=0,1,\dots$, so $x_i \in H(c) \subseteq \hat{H}(c_w)$.
Now $\abs{H(c)} \leq \abs{\hat{H}(c_w)} < s$ and so the $x_i$ take fewer than $s$ different values.
Thus, by the pigeonhole principle, there exist integers $0 \le i < j < s$ with $x_{2i} = x_{2j}$. 
Note that $2j + k \leq 2s + k \leq 2k$ (recall $k > 2s^2$) and so the words $c_{2i+1} \dots c_{2i+k}$
and $c_{2j+1} \dots c_{2j+k}$ do not `wrap around' the clock.
Suppose that $c_{2j+1} \dots c_{2j+k} <_{\textup{lex}} c_{2i+1} \dots c_{2i+k}$.
Consider replacing the subsequence $c_{2i+1}, \dots, c_{2i+k}$ of $c$ with $c_{2j+1},\dots,c_{2j+k}$.
The result would still be a $k$-clock: since $2j-2i$ is even, the new cyclic word is still alternating
and, since $\val(c_{2i+1} \dots c_{2i+k}) = \val(c_{2j+1} \dots c_{2j+k})$, the cyclic word still satisfies
the product condition. Since $c_{2j+1} \dots c_{2j+k} <_{\textup{lex}} c_{2i+1} \dots c_{2i+k}$,
and $c_{2i+1} \dots c_{2i+k}$ does not wrap around the clock, this new clock, $c'$, is lexicographically before~$c$.
Also, the replaced half of $c'$ has value $x_{2j} = x_{2i}$ which is in $H(c)$ and so $H(c') \cap H(c) \neq \emptyset$ so $c' \sim c \sim c_w$.
Therefore, $c'$ contradicts the minimality of~$c$.
Similarly, if $c_{2i+1} \dots c_{2i+k} <_{\textup{lex}} c_{2j+1} \dots c_{2j+k}$ then replacing the subsequence
$c_{2j+1}, \dots, c_{2j+k}$ of $c$ with $c_{2i+1}, \dots, c_{2i+k}$ yields a clock that is lexicographically before~$c$ (and in the same $\sim$-equivalence class).
Hence, the words $c_{2i+1} \dots c_{2i+k}$, $c_{2j+1} \dots c_{2j+k}$ are the same and so
$c_\ell = c_{\ell+2j-2i}$ for $2i+1\leq \ell \leq 2i+k$.
But then the substring $c_{2i+1} \dots c_{2j}$ is repeated at least $1+\floor{k/(2j-2i)}$ times in~$c$.
Now the word $c_{2i+1} \dots c_{2j}$ has length $2j-2i \leq 2s$ and so its value has order at most $s$ in~$G$.
Now $k/(2j-2i) > 2s^2/(2s) = s$ and so there is some initial segment, $u$, of $c_{2i+1} \dots c_{2i+2k}$
such that the length of $u$ is positive and at most $s(2j-2i)<2k$, and the value of $u$ is the identity.
Write $c_{2i+1}\dots c_{2i+2k}=uv$ and note that $\val(v)=1$ as $c$ is a clock.
Consider the moment when the algorithm finishes making its queries of length $k-1$. As both $u$ and $v$ are
of length less than $2k$, we know that $\val(u)=\val(v)=1$ at this point by \cref{l:alg}\ref{l:val-id}.
But then we know that $c$ is a $k$-clock. But $c_w \sim c$ and so we also know that $c_w$ is a $k$-clock,
which contradicts \cref{l:cb1}. Thus, if $w$ is a collision of length $k > 2s^2$, then $\abs{\hat{H}(c_w)} \geq s$.

We are now ready to complete the proof by showing that, for each integer $k > 2s^2$, of all the values of words
of length $k$ that are queried by the algorithm, at most a $1/s$-proportion are collisions.
Let $\cC_k$ be the set of collisions of length~$k$. 
By the definition of $\hat{H}$ and \cref{l:cb2}, $\hat{H}(c_w)$, $w \in \cC_k$, are pairwise disjoint sets.
Thus, by \cref{l:cb3}, the number of values of words of length $k$ that are queried is at least
\[
  \abs[\bigg]{\bigcup_{w\in\cC_k}\hat{H}(c_w)} = \sum_{w\in\cC_k} \abs[\big]{\hat{H}(c_w)} \geq s \cdot \abs{\cC_k}.
\]
Since the number of collisions of length $k$ is exactly $\abs{\cC_k}$, we have the required result.
\end{proof}

We are now ready to prove a $(1 + o(1))n$ bound for general groups.

\begin{theorem}\label{t:online}
 Let $G$ be an unknown group of \textup{(}known\textup{)} order $n$.  The group table of\/ $G$ can be determined within
 $\bigl(1 + O(\sqrt{\log\log n/\log n})\bigr) \cdot n$ queries.
\end{theorem}

\begin{proof}
The result holds for small $n$ by \cref{c:online2n} and so we may assume that $n$ is sufficiently large.
Let $s = \tfrac{1}{2} \sqrt{\log n/\log \log n}$, $t = \tfrac{1}{2}\sqrt{\log n \log \log n}$, and $m = \ceil{n^{1/2}}$.
Note that $4s^2(st)^{s^2 + 1}<(\log n) \cdot (\log n)^{\log n/(4\log \log n) + 1} < m$ provided $n$ is sufficiently large.
Note also that $t/\log t = \Theta(s)$.
It suffices to show that the group table of $G$ can be reconstructed in $n + O(n/s)$ queries.

First apply \cref{l:cyclic} to find the group table of some cyclic subgroup $C$ of $G$ in $\abs{C}$ queries.
If $\abs{C} \geq t$, then apply \cref{l:finish} to reconstruct the group table of $G$ in a further
$n - \abs{C} + 5n/\abs{C}$ queries. Overall, this has used $n + 5n/\abs{C} \leq n + 5n/t \leq n + 5n/s$ queries. 
    
Otherwise $\abs{C} < t$. We now define a step of a process. At the start of each step we have determined the group table
of some subgroup $B \leq G$ of size less than $t$ and we have made at most $2 \abs{B}$ queries thus far.
This holds for $B = C$. During a step:
\begin{itemize}
 \item Apply \cref{l:cyclic} to determine a cyclic subgroup $A \nleq B$ and its group table in at most
  $\abs{A\cup B}-\abs{B}$ queries. If $\abs{A} \geq s$, then exit the process (call this exit~1).
 \item Start the exploration algorithm on $A$ and $B$. If the $m$th query of the exploration algorithm is made,
  then immediately exit the process (call this exit~2).
 \item Otherwise, we finish the exploration algorithm in fewer than $m$ queries to find the group table for $\Span{A\cup B}$.
  If $\abs{\Span{A\cup B}} \geq t$, then exit the process (call this exit~3).
\end{itemize}
First suppose that we carry out a step without exiting. The number of queries made in the exploration algorithm is at
most $2(\abs{\Span{A \cup B}} - \abs{A \cup B})$ by \cref{l:sgrps-to-gen}. Together with the queries needed to find
$B$ and $A$, this gives at most
\[
 2\abs{B} + (\abs{A \cup B}-\abs{B}) + 2(\abs{\Span{A \cup B}}-\abs{A \cup B}) \leq 2\abs{\Span{A \cup B}}
\]
queries for the group table of $\Span{A \cup B}$ to be determined.
Furthermore, since exit~3 was not taken, $\abs{\Span{A \cup B}} < t$ and so we may start the next step with
$\Span{A \cup B}$ in place of~$B$.

In each step of the process, the subgroup $B$ gets larger. Since $\abs{G} > t$, the algorithm will eventually terminate at one of the three exits.
First suppose that exit~1 is taken and so $\abs{A} \geq s$. Thus far, a total of
$2\abs{B} + (\abs{A\cup B}-\abs{B}) < 2t + \abs{A}$ queries have been made and the group table of $A$ is determined.
Since $A$ is cyclic, it is generated by 1 element and so \cref{l:finish} implies that, within an additional
$n - \abs{A} + 5n/\abs{A}$ queries, the group table of $G$ can be reconstructed. This uses a total of
$n + 2t + 5n/\abs{A} \leq n + 2t + 5n/s = n + O(n/s)$ queries.

Next suppose that exit~2 is taken. In particular, since exit~1 is not taken, $\abs{A} < s$. At least $m$ queries of
the exploration algorithm are made. The number of possible alternating words of length at most $2s^2$ 
that could be queried is at most $2s^2 \cdot 2\abs{A}^{\ceil{s^2}}\abs{B}^{\ceil{s^2}} < 4s^2(st)^{s^2 + 1} < m$ and so, at the
point of the exit, the exploration algorithm had made all its queries of length at most $2s^2$. We will apply
\cref{l:online-technical}. Suppose that we have found a group element $x$ and we know that its order is greater than~$s$.
Apply \cref{l:cyclic} to reconstruct the group table of $C \coloneqq \Span{x}$ in $\abs{C}$ queries. Note that $\abs{C} > s$.
Apply \cref{l:finish} to reconstruct the group table of $G$ in an additional $n - \abs{C} + 5n/\abs{C}$ queries.
The total number of queries made is at most
\[
 2 \abs{B} + \abs{A} + m + \abs{C} + (n - \abs{C} + 5n/\abs{C}) 
 < n + 2t + s + m + 5n/s 
 = n + O(n/s).
\]
If no such $x$ is found, then finish running the exploration algorithm.
\Cref{l:online-technical} implies this recovers $\Span{A \cup B}$ within at most $(1 + \frac{1}{s}) \cdot \abs{\Span{A \cup B}}$
further queries. By \cref{l:sgrps-to-gen} the exploration algorithm applied to $A$ and $B$ uses at most $2 \abs{\Span{A \cup B}}$ 
queries. Since we took exit~2, $\abs{\Span{A \cup B}} \geq m/2$. Thus far we have made at most
\[
 2 \abs{B} + \abs{A} + m + \bigl(1+\tfrac{1}{s}\bigr) \cdot \abs{\Span{A \cup B}}
 \leq O(m) + \bigl(1+\tfrac{1}{s}\bigr) \cdot \abs{\Span{A \cup B}}
\]
queries. Note that $\Span{A \cup B}$ can be generated by at most $\log_2 \abs{\Span{A \cup B}} = O(\log \abs{\Span{A \cup B}})$
elements. Applying \cref{l:finish} reconstructs the group table of $G$ in a further
$n - \abs{\Span{A \cup B}} + O(n/\abs{\Span{A \cup B}} \cdot \log \abs{\Span{A \cup B}})$ queries.
The total number of queries made is
\begin{align*}
 O(m) + \abs{\Span{A \cup B}}/s &+ n + O(n/\abs{\Span{A \cup B}} \cdot \log \abs{\Span{A \cup B}}) \\
 \leq \ & O(m) + n/s + n + O((n \log(m/2))/(m/2)) \\
 = \ & n + O(m) + n/s + O(n^{1/2}\log n) = n + O(n/s).
\end{align*}
Finally, suppose that exit~3 is taken. Since exit~1 was not taken, $\abs{A} < s$. Since exit~2 was not taken,
fewer than $m$ queries were made in the exploration algorithm and so the number of queries made thus far
is at most $2 \abs{B} + \abs{A} + m = O(m)$. Since exit~3 is taken, $\abs{\Span{A \cup B}} \geq t$.
Note that $\Span{A \cup B}$ can be generated by at most $\log_2 \abs{\Span{A \cup B}} = O(\log \abs{\Span{A \cup B}})$ elements.
Applying \cref{l:finish} reconstructs the group table of $G$ in a further
$n - \abs{\Span{A \cup B}} + O(n/\abs{\Span{A \cup B}} \cdot \log \abs{\Span{A \cup B}})$ queries.
The total number of queries made is
\begin{align*}
 & O(m) + n - \abs{\Span{A \cup B}} + O(n/\abs{\Span{A \cup B}} \cdot \log \abs{\Span{A \cup B}}) \\
 \leq \ & O(m) + n + O((n \log t)/t) = O(m) + n + O(n/s) = n + O(n/s).
\end{align*}
In all cases the group table of $G$ is reconstructed in a total of $n + O(n/s)$ queries, as required.
\end{proof}

Together with the lower bound given by \cref{t:onlinelower}, \cref{t:online} shows that the minimum number of queries guaranteed to identify the group table of $G$ is $(1 + o(1))n$. \Cref{r:onlinen} shows that if $G$ is abelian, then the $o(n)$ error term is not necessary. We conjecture that this is the case without the restriction that $G$ is abelian.

\begin{conjecture}\label{con:online}
 Let $G$ be an unknown group of known order~$n$. 
 There is a deterministic online algorithm that identifies the group table of $G$ within $n$ queries.
\end{conjecture}

\section{Improved randomised algorithm for abelian groups}\label{s:online-abelian}

In the case when $G$ is known to be abelian, we can avoid all collisions and so reconstruct the
group table deterministically in $n$ queries. However, it is possible to do slightly better.
The idea is to identify most of the elements of~$G$, using one query per new element, but leave
some random subset of group elements unidentified. Thus, we are left with the task of matching
the remaining unidentified elements with the remaining missing values in~$G$.
We make a set of $k-1$ queries involving $k$ elements, where $k=\Theta(\log n)$, and construct
these queries so that there is a one parameter family of possible solutions for the $k$ unidentified elements.
However, in such a possible solution, all $k$ elements have to correspond to missing values
not used by any of the identified elements. Due to the random nature of this set,
it is unlikely that any solution other than the correct one will have this property.
Thus, it is possible to identify $k$ elements with $k-1$ queries. We repeat this process until
all group elements are identified, saving one query on average every $\Theta(\log n)$ elements.
We start with a technical lemma that allows us to choose a suitable random set $S$ of $G$
that we will initially leave unidentified.

\begin{lemma}\label{l:technical}
 There exists an absolute constant $m_0$ such that for any $S_0\subseteq G$ of size $\abs{S_0}\ge m_0$,
 there exists a subset\/ $S\subseteq S_0$ of size $\abs{S} \ge \abs{S_0}/2$ such that,
 for all\/ $t\ne 1$, we have $\abs{tS \cap S} \le \frac{9}{16} \abs{S}$.
\end{lemma}

\begin{proof}
Select $S$ by taking each element of $S_0$ independently with probability~$\frac{1}{2}$.
Fix $t \in G \setminus \set{1}$. Clearly we may assume that $t\in S_0S_0^{-1} \coloneqq \set{xy^{-1}:x,y\in S_0}$ as
otherwise $tS\cap S\subseteq tS_0\cap S_0=\emptyset$.

Let $m \coloneqq \abs{S_0}$.
The size of $tS \cap S$ is a function of the independent random variables $\id(x \in S)$ (for $x \in S_0$).
Furthermore, whether or not some $x \in S_0$ is included in $S$ changes the value of $\abs{tS \cap S}$ by at most 2.
Each element of $S_0$ lies in $tS \cap S$ with probability at most $\frac{1}{4}$ and so
$\E \abs{tS \cap S} \leq \frac{1}{4}m$. 
Therefore, McDiarmid's bounded differences inequality implies that
\begin{align*}
 \Prb\bigl(\abs{tS \cap S} \geq \tfrac{9}{32}m\bigr)
 & \leq \Prb\bigl(\abs{tS \cap S} - \E \abs{tS \cap S} \geq \tfrac{1}{32}m\bigr) \\
 & \leq \exp\Bigl(-\frac{\tfrac{2}{32^2}m^2}{4m}\Bigr) = \exp\bigl(-m/2048\bigr),
\end{align*}
which is exponentially small in~$m$.
Taking a union bound over $t\in S_0S_0^{-1}\setminus\set{1}$ and noting that $\abs{S_0 S_0^{-1}} \le m^2$,
we see that with exponentially small failure probability,
$\abs{tS \cap S} < \frac{9}{32}m$ holds for all $t \in G \setminus \set{1}$.
Finally, $\abs{S} \sim \Bin(m, 1/2)$ and so $\abs{S} \ge m/2$ occurs
with probability at least $\frac{1}{2}$. Thus, assuming $m$ is sufficiently large,
there is a choice of $S$ for which $\abs{S} \ge m/2$ and, for every $t \in G \setminus \set{1}$,
$\abs{t S \cap S} < \frac{9}{32} m \le \frac{9}{16}\abs{S}$, as required.
\end{proof}

\begin{theorem}\label{t:onlineabelian}
 If\/ $G$ is assumed abelian, then there is a randomised algorithm that always determines the group table of\/ $G$ in $n$ queries and, with high probability, does so in $n-\Theta(n/\log n)$ queries.
\end{theorem}

\begin{proof}
By \cref{r:onlinen}, the result holds for bounded $n$, so we may assume that $n$ is sufficiently large.
Pick any $a\in G$ and construct powers $a\cdot a=a^2$, $a\cdot a^2=a^3$, \dots, until either we encounter $a=a^{k+1}$
again, or we reach $a^{\ceil{n/2}}$. In this second case
we also query $a^{\ceil{n/2}}\cdot a^{\floor{n/2}}=1$.

In the first case $a^k=1$ and we have determined a proper cyclic subgroup $H=\set{1=a^k,a,a^2,\dots}$
together with its group table in exactly $k=\abs{H}$ queries. This also holds in the second case when $n$ is even and $a^{n/2}=1$. Otherwise, we have identified
a subgroup $H=\{1\}$ and distinct elements $a,a^2,\dots,a^{\ceil{r/2}}\notin H$ where $r=\abs{G:H}=n$.

In general, if we have identified a proper
subgroup $H$ in $\abs{H}$ queries, pick some $a\notin H$ and determine, for $i=1,2,\dots$ in turn,
the powers $a^i$ and then all elements $a^ih$, $h\in H\setminus\set{1}$. We continue until either $a^i\in H$
or we have determined $a^{\ceil{r/2}}$, where $r=\abs{G:H}$.
If we find some $a^i\in H$ then we have determined a larger proper subgroup $H'=\Span{H \cup \set{a}}$.
Note that not only have we identified all elements of $H'$, we also know the group table of $H'$
as $H'$ is abelian and we know the value of $a^i\in H$.
It is also easy to see that we will have used exactly $\abs{H'}$ queries in total at this point.
We repeat the process with $H'$ in place of $H$ until eventually we encounter the remaining case,
where we have identified $a^ih$ for all $h\in H$ and $0\le i< r/2$, where $r=\abs{G:H}$, and also $a^{\ceil{r/2}}$.
We also identify $a^r=a^{\floor{r/2}}\cdot a^{\ceil{r/2}}\in H$. This allows us to identify
$G$ up to isomorphism as $G=\Span{H \cup \set{a}}$ is abelian and we know the value of $a^r\in H$.

The total number of queries used so far is at most the number of elements identified (namely $\ceil{r/2}\abs{H}+1$).
Any other element $a^ih$ can now be identified in one query as $a^{\ceil{r/2}}\cdot a^{i-\ceil{r/2}}h$.
We use this to identify all elements of the form $a^ih$ with
$3r/4\le i<r$. Let $S_0$ be the set of remaining expressions, i.e., those of the form $a^ih$
with $r/2\le i<3r/4$ (except for $a^{\ceil{r/2}}$). By considering each possible value of $r\bmod4$
in turn, one can check that $\abs{S_0} = \ceil{\frac{r-1}{4}} \frac{n}{r}-1$, and that for all $r\ge2$,
$\abs{S_0}\ge n/5-1$ (the worst case is when $r=5$). Let $S$ be the subset of $S_0$ given by \cref{l:technical}. Since the group structure is known, we can find such a set $S$ without making any further queries to the group table.
Identify every element of $S_0 \setminus S$, using one query per element. Let $R$ be the set of remaining unidentified labels. It now suffices to identify the elements
of $R$ with their corresponding group elements in~$S$. It is easy to see that the product of any
two elements of $R$ does not lie in $R$ (as it is of the form $a^ih$ with $0\le i<r/2$), so is an element
that has been identified.

Set $\ell \coloneqq \ceil{8 \log n}$ and $B \coloneqq \floor{\abs{S}/(4 \ell)}$. Pick a uniformly random ordering of $R$ (this induces an unknown, uniformly random ordering of $S$) and divide the first $B \ell$ elements of $R$ into $B$ consecutive blocks of length $\ell$. For each block $a_1, \dots, a_\ell$, query the products $a_1 a_2$, $a_2 a_3$, \ldots, $a_{\ell - 1} a_\ell$. Each answer is an already identified group element. 
If the values of $a_1, \dots, a_\ell$ are still ambiguous, then make the further query $a_1 \cdot a^{\ceil{r/2}}$ which determines the value of $a_1$ (note that $a_1 \cdot a^{\ceil{r/2}}$ is not in $S_0$) and so of $a_1, \dots, a_\ell$. This determines the values of all elements of the block in $\ell$ queries. We now show that, with high probability, the further query was not required and so $\ell - 1$ queries sufficed.

Let $x_1, \dots, x_\ell \in S$ be the true values of a particular block. Any solution $y_1, \dots, y_\ell$ to the equations
\[
y_i y_{i + 1} = x_i x_{i + 1} \qquad (1 \leq i < \ell)
\]
has the form
\[
y_i = x_i t^{(-1)^{i + 1}}
\]
for some $t \in G$. The choice $t = 1$ gives the actual solution. Fix $t \neq 1$. We bound the probability that all
the $y_i = x_i t^{(-1)^{i + 1}}$ belong to $S$. Since $B \ell \leq \abs{S}/4$, at least $\frac{3}{4} \abs{S}$ elements
of $S$ do not appear amongst the elements of $S$ whose values are determined during these queries. Note that
$y_i = x_i t \in t S$ if $i$ is odd and $y_i = x_i t^{-1} \in t^{-1} S$ if $i$ is even.
Hence, depending on the parity of~$i$, the condition $y_i \in S$ implies either that $x_i \in S \cap tS$ or
that $x_i \in S \cap t^{-1}S$. The size of each of these sets is at most $\frac{9}{16} \abs{S}$ by \cref{l:technical}.
Therefore,
\[
\Prb(y_i \in S \mid x_1, \dots, x_{i - 1}, \text{previous blocks} ) \leq \frac{\tfrac{9}{16} \abs{S}}{\tfrac{3}{4} \abs{S}} = \frac{3}{4}.
\]
Therefore, for each fixed $t \neq 1$,
\[
\Prb(y_1, \dots, y_\ell \in S) \leq \bigl(\tfrac{3}{4}\bigr)^\ell \leq \bigl(\tfrac{3}{4}\bigr)^{8 \log n} \leq n^{-2.3}.
\]
Taking a union bound over $t \in G \setminus \set{1}$, the probability that a particular block has a second possible solution is at most $n^{-1.3}$. Thus, with failure probability at most $n^{-1.3}$, the values of the $\ell$ elements in the block are determined with $\ell - 1$ queries (rather than the $\ell$ queries that might be used). Since there are at most $n$ blocks, with failure probability at most $n^{-0.3} = o(1)$, the values of the $B \ell$ elements of $R$ in the $B$ blocks are determined in $B(\ell - 1)$ queries. Furthermore, the algorithm always uses at most $B \ell$ queries.

Finally, identify all remaining elements $x\in R$ by
querying the product $x\cdot a^{\ceil{r/2}}$, whose value lies outside $S_0$ and is therefore already
known. In total the number of queries is at most $n$ and, with high probability, it is at most $n - B = n - \floor{\abs{S}/(4 \ell)} \leq n - \floor{\abs{S_0}/(8 \ell)} = n - \Theta(n/\log n)$.
\end{proof}

\begin{remark}
The algorithm deterministically reconstructs the group table in at most $n$ queries, and with high probability takes $\Theta(n/\log n)$ fewer queries.
It is clear from the algorithm that it always takes at least $n-O(n/\log n)$ queries. Hence, it actually
uses $n-\Theta(n/\log n)$ queries in expectation, and this is best possible up to the constant
implicit in the $\Theta(\cdot)$ notation by \cref{t:onlinelower}.
\end{remark}

\section{Open problems}

In addition to \cref{con:online}, here is one further problem concerning the reconstruction of substantially coarser properties of the group.

\begin{problem}\label{prob:coarse-properties}
    How many random queries are needed to determine what the group is up to isomorphism\textup{?} To determine whether it is abelian\textup{?}
\end{problem}

We note that, in the deterministic online-query regime, $\Omega(n)$ queries are still required to solve \cref{prob:coarse-properties}: the cyclic and dihedral groups of order $2n$ both have cyclic subgroups of order~$n$. If all queries made thus far happen to only involve elements of this cyclic subgroup, then we cannot differentiate the two larger groups, as there is no reliable way to find an element not in this subgroup. A randomised algorithm would, of course, avoid this issue, and it is not hard to find such an algorithm that would, with high probability, quickly distinguish these groups.

{
\setlength{\parskip}{2pt plus 0.3ex minus 0.3ex}

\newcommand{\etalchar}[1]{$^{#1}$}

}

\end{document}